\documentclass[11pt]{article}
\usepackage{amsmath,amssymb,amsthm}
\usepackage{geometry,anysize,xcolor,chngcntr}
\counterwithin{equation}{section} 
\numberwithin{equation}{section} 
\usepackage{titlesec}
\titleformat{\section}
{\normalfont\Large\bfseries}
{\thesection.}  
{0.5em}
{}
\newtheorem{theorem}{Theorem}[section]
\newtheorem{remark}[theorem]{Remark}
\newtheorem{corollary}[theorem]{Corollary}
\newtheorem{lemma}[theorem]{Lemma}
\marginsize{2.5cm}{2.5cm}{2.5cm}{2.5cm}
\begin{document}
	\title{\textbf{Noncommutative von Bahr--Esseen  inequality with applications}}
	\date{}
	\maketitle
	\vspace{-60 pt}
\begin{center}
\author{{\bf Nguyen Van Quang} \footnote{
		
		{\fontsize{8pt}{24pt}\selectfont \itshape E-mail address:nvquang@hotmail.com $\&$ quangnv@vinhuni.edu.vn  (N.V. Quang)}}\\
	
	{\fontsize{9pt}{24pt}\selectfont
		\emph{Department of Mathematics, Vinh University, Nghe An Province, Viet Nam}\\
}}
\end{center}

\begin{abstract}
In this paper, we establish the von Bahr–Esseen inequality for pairwise independent self-adjoint operators. As applications, the Kolmogorov–Feller weak law of large numbers for sequences of independent and identically distributed self-adjoint operators is extended and  improved. Furthermore, we obtain several additional results on mean convergence and complete moment convergence for pairwise independent operators. 
\end{abstract}

\section{Introduction}\quad
Probability and moment inequalities play a fundamental role in probability theory and statistics. Therefore, it is of great importance to develop new inequalities, as well as to generalize and extend classical results and explore their potential applications.
 
In \cite{Ba},  von Bahr and Esseen showed that for $1\le r\le2$ and any sequence $\{X_n,n\ge1\}$ of  independent random variables with $EX_n=0$ and $E|X_n|^r<\infty$,
\begin{equation}\label{equ1}
E\left|\sum_{k=1}^{n}X_k\right|^r \le c_r \sum_{k=1}^{n}E|X_k|^r , \qquad n\ge1,
\end{equation}
where $c_r$ depends only on $r$.

Inequality (\ref{equ1}) has by now been extensively developed and applied in a variety of directions; see, for instance, Chatery \cite{Cha}, Chen et al. \cite{CBS}, Armstrong el al.\cite{A}, Bryc et al.\cite{Bry}, Lei et al. \cite{le} and the references therein.

One of the central problems in noncommutative probability theory is the extension of classical inequalities to the noncommutative setting; see \cite{Ju1, Ju2, Ra,Ra2,  Bry, st, Ta} and the references therein.

In this paper, we establish the von Bahr–Esseen  inequality for pairwise independent self-adjoint operators. As applications, the Kolmogorov–Feller weak law of large numbers for sequences of independent and identically distributed self-adjoint operators is extended and improved.  We further obtain several other results on mean convergence and complete moment convergence for pairwise independent operators.

To obtain the main results, we combined classical probability methods    with techniques from operator theory. Furthermore, we developed new properties regarding the spectral projections of the measurable operators. 

\section{Preliminaries}\quad
Throughout this paper, we denote by $C$ a positive constant which may not necessarily be the same in each case, and let $\tau$ be a faithful normal unital trace on a von Neumann subalgebra $\mathcal{A}$ of $\mathcal{B}(H)$ (the von Neumann algebra of all bounded linear operators on a Hilbert space $H$). It is well known that every densely defined closed operator $X$ on $H$ admits its polar decomposition $X = U |X|$ with a partial isometry $U$ and $\left|X\right|=(X^*X)^{1/2}$. For a densely defined closed operator $X$ on $H$,
$X$ is said to be \textit{affiliated} to $\mathcal{A}$ if $U$ and all the spectral projections of $\left|X\right|$ belong to the von Neumann algebra $\mathcal{A}$.

Since $\tau$ is unital, i.e., $\tau(I)=1$ (for the identity operator $I$ on $H$),
for any $t \geq 0$, $\tau \left(e_{(t,\infty)} (|X|)\right)<\infty$, where $e_{(t,\infty)}(|X|)$ denotes the spectral measure of the self-adjoint element $|X|$ corresponding to the interval $(t,\infty)$. Therefore, a closed densely defined operator $X$ affiliated with $\mathcal{A}$ is said to be \textit{measurable} (or \textit{$\tau$-measurable}, {see \cite{Fack-Kosaki86})}. The set of all measurable operators $X$ on $H$, i.e., $X$ is affiliated with $\mathcal{A}$, is denoted by $L^0(\mathcal{A},\tau)$.

Let $0 < p < \infty$. We denote by $L^p(\mathcal{A},\tau)$ the space of all 
$X \in L^0(\mathcal{A},\tau)$ such that
\begin{align}\label{equ 2}
\|X\|_p := \big[\tau(|X|^p)\big]^{\frac{1}{p}} < \infty.
\end{align}

It is well known that for $0 < p \leq q < \infty$,
\begin{align}\label{equ 3}
\|X\|_p \leq \|X\|_q.
\end{align}
Consequently, 
\begin{align*}
\mathcal{A} \equiv L^{\infty}(\mathcal{A},\tau) \subset L^q(\mathcal{A},\tau) 
\subset L^p(\mathcal{A},\tau) \subset L^0(\mathcal{A},\tau).
\end{align*}
Moreover, for $p \geqslant 1$, the space $L^p(\mathcal{A}, \tau)$ is a Banach space. If $0 < p < 1$, then for all $X, Y \in L^p(\mathcal{A}, \tau)$,
\begin{align}\label{equ 4}    \|X + Y\|_p^p \leqslant \|X\|_p^p + \|Y\|_p^p
\end{align}
and $L^p(\mathcal{A}, \tau)$ is a quasi-Banach space (see \cite{Fack-Kosaki86} and references cited therein).


Two subalgebras $\mathcal{A}_1$ and $\mathcal{A}_2$ of $\mathcal{A}$ are said to be {\it independent} if $$ \tau(XY)=\tau(X)\tau(Y)$$
for all $X\in \mathcal{A}_1$ and all $Y\in \mathcal{A}_2$.
Operators $X,Y \in L^0(\mathcal{A},\tau)$ are independent if the von Neumann algebras $W^*(X)$ and $W^*(Y)$ generated by $X$ and $Y$, respectively, are independent.

For two self-adjoint measurable operators $X$ and $Y$ in $L^0(\mathcal{A},\tau)$,
we say that $X$ and $Y$ are \textit{identically distributed} if $\tau(e_B(X))=\tau(e_B(Y))$
for any Borel subset $B$ of real line $\mathbb{R}$.

A sequence $\{X_n, n \geqslant 1\}\subset L^0(\mathcal{A},\tau)$ is said to be \textit{pairwise independent} if, for all $m,n\in \mathbb{N}\;\text{ and}\; m\ne n$, the algebras $W^*(X_m)$ and $W^*(X_n)$ are independent. 

The sequence $\{X_n,n\geq 1\}$ {\it converges in measure} to $X$ if, for any  $\epsilon>0$, $\tau\left[e_{(\epsilon,\infty)}(|X_n-X|)\right]\rightarrow 0$ as $n\rightarrow \infty$.

A sequence $\{X_n,n\geq 1\}\subset L^p(\mathcal{A},\tau)$ is said to {\it converge in $\mathcal{L}_p$} to a measurable operator $X$, denote by $X_n \xrightarrow{\mathcal{L}_p} X$,  if $\tau(|X_n-X|^p)\rightarrow 0$ as $n\rightarrow \infty$. If $0<p_1<p_2$, then by the  increasing in p of $\|.\|_p$, the convergence in $\mathcal{L}_{p_2}$ implies the convergence in $\mathcal{L}_{p_1}$.
 
Clearly, if $X_n\rightarrow X$ in $\mathcal{L}_p$ ($p >0$),  then using the fact that, for any $\epsilon>0$, $$\tau\left[e_{(\epsilon,\infty)}(|X_n-X|)\right]\leq \dfrac{\tau(|X_n-X|^p)}{\epsilon^p},$$ we easily can get $X_n\rightarrow X$ in measure.


Two projections $p$ and $q$ are said to be \textit{equivalent}, denoted by $p\sim q$ if there exists a partial isometry $U$ in $\mathcal{A}$ such that $U^*U=p$ and $UU^*=q$. We denote $p\prec q$ if $p$ is equivalent to a subprojection of $q$. If $p\wedge q=0$, then $p\sim (p\vee q-q)\leqslant q^{\perp}$ (the orthogonal complement of $q$),
i.e., $p\prec q^{\perp}$ and so it holds that $\tau(p)\leqslant \tau(q^{\perp})$.


\section{The von Bahr--Esseen Inequality}\quad

First, we establish several properties regarding the spectral projections of operators.

\begin{lemma} \label{l3.1}
	Let $X$ be a self-adjoint operator and let $f:\mathbb{R}\rightarrow \mathbb{R}$ be a measurable function.
	Then for all Borel subset $\Delta$ of $\mathbb{R}$, we have
	\begin{align*}
		e_{\Delta}(f(X))=e_{f^{-1}(\Delta)}(X).
	\end{align*}
\end{lemma}

\begin{proof}
	The proof is straightforward by applying spectral representation of $X$ and the well know formula
	\begin{align*}
		\int_{\mathbb{R}}f(x)d\mu(x)=\int_{\mathbb{R}}x d(\mu_{f}(x)),
	\end{align*}
	where $\mu_{f}$ is the measure defined by $\mu_{f}(\Delta)=\mu(f^{-1}(\Delta))$.
\end{proof}	
	
The following lemma is one of the key tools to prove the main results.
\begin{lemma} \label{l3.2} Let $X$ be a self-adjoint operator and $z\geq y\geq |x|$. Then 
\[
{e}_{(z,\infty)}(|X|)
\;\le\;
{e}_{(z-y,\infty)}(|X-x|).
\]
\end{lemma}

\begin{proof}
Set \[
\Delta_t^1=\{t: \;\;|t|> z\},\;\;\; \Delta_t^2=\{t: \;\;|t-x|> z-y\}
f(t)=\mathbf{1}_{\Delta_t^1},\;\;
g(t)=\mathbf{1}_{\Delta_t^2}. 
\]
Clearly, 
$ f(t)\leq g(t)$ for all $t\in \mathbb{R}$ which implies that 
$ f(X)\leq g(X)$.\\
Applying Lemma \ref{l3.1} for measurable functions $h(t)=|t|$ and. $k(t)=|t-x|$, we get
	\begin{align*}
		&{e}_{(z,\infty)}(|X|)={e}_{(z,\infty)}(h(X))={e}_{\Delta_t^1}(X)=f(X)\\
		&\leq g(X)={e}_{\Delta_t^2}(X)= {e}_{(z-y,\infty)}(k(X))={e}_{(z-y,\infty)}(|X-x|).
	\end{align*}
	This completes the proof.
\end{proof}
\begin{lemma}[\cite{QSS1}, Lemma 2.3]\label{l3.3} Let $X\in L^0(\mathcal{A},\tau)$ and let $g: (0;\infty)\rightarrow (0;\infty)$ be a nondecreasing function such that $\tau (g(|X|))<\infty$. Then, for each $\varepsilon>0$, we have 
	$$\tau\left(e_{[\varepsilon,\infty)}(|X|)\right)\le \dfrac{\tau(g(|X|))}{g(\varepsilon)}.$$
\end{lemma}
We need one more lemma.
\begin{lemma}[$C_r$ inequality]\label{l3.4} Suppose that $r>0$ and $X_1, X_2, \cdots, X_n$ are  elements of $L^r(\mathcal{A},\tau)$. Then 
	\begin{align}\label{equ:5}
	\tau\left(|X_1+X_2+\cdots +X_n|^r\right)\le C_r\left[ \tau(|X_1|^r)+\tau(|X_2|^r)+\cdots+\tau(|X_n|^r)\right],
	\end{align}
where $C_r=\max\{1,n^{r-1}\}$.
\end{lemma}
\begin{proof} For $0<r<1$, using (\ref{equ 4}), we obtain
	\begin{align*}
	&\tau \left(|X_1+X_2+\cdots +X_n|^r\right)= \left\|X_1+X_2+\cdots +X_n\right\|^r_r\\
	&\leq \|X_1\|^r_r+\|X_2\|^r_r+\cdots+\|X_n\|^r_r
	=\left[ \tau(|X_1|^r)+\tau(|X_2|^r)+\cdots+\tau(|X_n|^r)\right].
	\end{align*}
For the case where $r\geq1$,

\begin{align*}
	\tau \left(|X_1+X_2+\cdots +X_n|^r\right)&= \left\|X_1+X_2+\cdots +X_n\right\|^r_r\\
	&\leq \left(\|X_1\|_r+\|X_2\|_r+\cdots+\|X_n\|_r\right)^r\\
	&\leq c_r\left(\|X_1\|^r_r+\|X_2\|^r_r+\cdots+\|X_n\|_r\right)^r\\
	&=\left[ \tau(|X_1|^r)+\tau(|X_2|^r)+\cdots+\tau(|X_n|^r)\right],
\end{align*}
where in the last inequality, we using the elementary inequality 
	\[
	|x_1+x_2+\cdots+x_n|^r\le C_r\left( |x_1|^r+|x_2|^r+\cdots+|x_n|^r\right)
	\]
	for $n$ positive numbers $\|X_1\|_r, \|X_2\|_r,\cdots,\|X_n\|_r$.
\end{proof}

The following theorem states the main result of this section.
 \begin{theorem}\label{t3.5} Let $1<r<2$ and let $\{X_n,n\ge1\}$ be a sequence of pairwise independent self–adjoint operators
with $\tau(X_n)=0$ and $\tau(|X_n|^r)<\infty$ for all $n\ge1$.
Then there exists a constant $c_r>0$ depending only on $r$ such that
\begin{equation}\label{equ10}
\tau\!\left(
\left|
\sum_{k=1}^{n} X_k
\right|^r
\right)
\le
c_r
\sum_{k=1}^{n}
\tau(|X_k|^r),
\qquad n\ge1.
\end{equation}
\end{theorem}

\begin{proof}

Let
\[
M_n=\sum_{k=1}^{n}\tau(|X_k|^r).
\]
Without loss of generality, we may assume that $M_n>0$. We have
\begin{align}\label{equ:6}
\tau\!\left(
\left|
\sum_{k=1}^{n}X_k
\right|^r
\right)
&=
\int_{0}^{\infty}
\tau\!\left(
e_{(t^{1/r},\infty)}
\Big(
\big|\sum_{k=1}^{n}X_k\big|
\Big)
\right)
 dt .
\end{align}
Let $\varepsilon>0$. Split the integral at $(1+\varepsilon)M_n$, we get

\begin{align}\label{equ:7}
\tau\!\left(
\left|
\sum_{k=1}^{n}X_k
\right|^r
\right)
&=
\int_{0}^{(1+\varepsilon)M_n}\tau\!\left(
e_{(t^{1/r},\infty)}
\Big(
\big|\sum_{k=1}^{n}X_k\big|
\Big)
\right)
 dt 
+
\int_{(1+\varepsilon)M_n}^{\infty}\tau\!\left(
e_{(t^{1/r},\infty)}
\Big(
\big|\sum_{k=1}^{n}X_k\big|
\Big)
\right)
 dt 
\end{align}
The first integral is bounded by
\[
(1+\varepsilon)M_n.
\]

\medskip

\noindent
To estimate
\[
I=\int_{(1+\varepsilon)M_n}^{\infty}\tau\!\left(
e_{(t^{1/r},\infty)}
\Big(
\big|\sum_{k=1}^{n}X_k\big|
\Big)
\right)dt,
\]
we set  $S_n=\sum\limits_{k=1}^{n}X_k$ and for $t>0$
\begin{align*}
Y_k(t) = X_k e_{[0,t^{1/r}]}(|X_k|), \quad
\widetilde{S}_n(t)=\sum\limits_{k=1}^{n}\;Y_k(t).
\end{align*}
It is easy to check that 
\begin{align*}
p\equiv e_{(t^{1/r},\infty)} \left(\left|S_n\right|\right)\wedge e_{[0,t^{1/r}/(1+\varepsilon/2))} \left(\left|\widetilde{S}_n(t)\right|\right)
\wedge \bigwedge\limits_{k=1}^n e_{[0,t^{1/r}]} \left(\left|X_k\right|\right)
=0.
\end{align*}
This implies
\begin{align*}
e_{(t^{1/r},\infty} \left(\left|S_n\right|\right)
& \prec e_{[t^{1/r}/(1+\varepsilon/2),\infty)}\left(\left|\widetilde{S}_n\right|\right)
\vee \Big(\bigvee\limits_{k=1}^{n}e_{(t^{1/r},\infty)}(\left|X_k\right|)\Big).
\end{align*}
Hence
\begin{align*}
\tau(e_{[t^{1/r},\infty)}\left(\left|S_n\right|\right))
&\leq \tau\left( e_{[t^{1/r}/(1+\varepsilon/2),\infty)}\left(\left|\widetilde{S}_n\right|\right)\right)
+\sum_{k=1}^n\tau\left(e_{(t^{1/r},\infty)}(\left|X_k\right|)\right).
\end{align*}
Therefore,
\begin{align*}
I&=\int_{(1+\varepsilon)M_n}^{\infty}\tau(e_{[t^{1/r},\infty)}\left(\left|S_n\right|\right))dt\\
&\leq \int_{(1+\varepsilon)M_n}^{\infty}\tau\left( e_{[t^{1/r}/(1+\varepsilon/2),\infty)}\left(\left|\widetilde{S}_n\right|\right)\right)dt
+\sum_{k=1}^n\int_{(1+\varepsilon)M_n^{1/r}}^{\infty}\tau\left(e_{(t^{1/r},\infty)}(\left|X_k\right|)\right)dt\\
&= I_1+I_2.
\end{align*}
For $I_2$, we have 
\begin{equation}\label{equ:8}
	I_2\le \sum_{k=1}^n\int_0^\infty \tau\left(e_{(t^{1/r},\infty)}(\left|X_k\right|)\right)dt = \sum_{k=1}^n\tau (|X_k|^r) =M_n.
\end{equation}
For $I_1$, note that 
\begin{align} \sup_{t\ge (1+\varepsilon)M_n} t^{-1/r}\left|\tau(\widetilde{S}_n) \right| &= \sup_{t\ge (1+\varepsilon)M_n} t^{-1/r} \left| \sum_{k=1}^n \tau(X_k e_{(t^{1/r},\infty)}(|X_k|)) \right| \notag\\ 
&\le \sup_{t\ge (1+\varepsilon)M_n} t^{-1/r} \sum_{k=1}^n \tau(|X_k| e_{(t^{1/r},\infty)}(|X_k|))\notag\\ 
&\le \sup_{t\ge (1+\varepsilon)M_n} t^{-1/r}\cdot t^{1/r-1} \sum_{k=1}^n \tau(|X_k|^r e_{(t^{1/r},\infty)}(|X_k|))\notag\\ 
&\le (1+\varepsilon)^{-1}M_n^{-1}\cdot M_n =(1+\varepsilon)^{-1}. \label{equ:9}
\end{align} 

Since $W^*(Y_n) \subset W^*(X_n)$, the pairwise independence of the sequence $\{X_n, n\ge1\}$ implies that $\{Y_n, n\ge1\}$ is also pairwise independent. Consequently,   $\{Y_n-\tau(Y_n), n\ge1\}$  is the sequence of 
orthogonal operators in the Hilbert space $L^2(\mathcal{A},\tau)$. By applying this fact, along with (\ref{equ:9}), Lemma \ref{l3.2} for $z=t^{1/r}(1+\varepsilon/2)^{-1},\;\;y=t^{1/r}(1+\varepsilon)^{-1},\;\; x= \tau(\widetilde{S}_n)$ (with $t\ge (1+\varepsilon)M_n$),  and Lemma \ref{l3.3} for $g(x)=x^2$, we obtain
\begin{align}
 I_1 &\le \int_{(1+\varepsilon)M_n}^{\infty} \tau \Bigg( e_{([(1+\varepsilon/2)^{-1}-(1+\varepsilon)^{-1}]t^{1/r} , \infty)} (\left|\widetilde{S}_n-\tau (\widetilde{S}_n)\right| )dt \notag\\ 
&\leq  [(1+\varepsilon/2)^{-1}-(1+\varepsilon)^{-1}]^{-2} \int_{(1+\varepsilon)M_n}^{\infty} t^{-2/r} \tau (\left|\widetilde{S}_n-\tau (\widetilde{S}_n)\right|^2 )dt \notag\\ 
&= [(1+\varepsilon/2)^{-1}-(1+\varepsilon)^{-1}]^{-2} \int_{(1+\varepsilon)M_n}^{\infty} t^{-2/r} \tau \big(\left|\sum_{k=1}^n\big(Y_k(t)-\tau (Y_k(t))\big)\right|^2 \big)dt \notag\\ 
&=  [(1+\varepsilon/2)^{-1}-(1+\varepsilon)^{-1}]^{-2} \sum_{k=1}^n \int_{(1+\varepsilon)M_n}^{\infty} t^{-2/r}  \tau \big(\big|Y_k(t)-\tau (Y_k(t))|^2 \big)dt\notag\\ 
&\leq  [(1+\varepsilon/2)^{-1}-(1+\varepsilon)^{-1}]^{-2} \sum_{k=1}^n \int_{(1+\varepsilon)M_n}^{\infty} t^{-2/r} \tau \big(\big|Y_k(t)|^2 \big)dt\notag\\ 
&=  [(1+\varepsilon/2)^{-1}-(1+\varepsilon)^{-1}]^{-2} \sum_{k=1}^n \int_{(1+\varepsilon)M_n}^{\infty} t^{-2/r} \tau\big(X_k^2 e_{[0, t^{1/r}]}(|X_k|)\big)dt.\label{equ:10}
\end{align}

 For every $1\le k\le n$, \begin{align}
  &\int_{(1+\varepsilon)M_n}^{\infty} t^{-2/r} \tau\big(X_k^2 e_{[0, t^{1/r}]}(|X_k|)\big)dt. \notag\\ 
 &\le \int_{(1+\varepsilon)M_n}^{\infty} t^{-2/r}dt \int_0^{t^{2/r}} \tau\big( e_{[y^{1/2},\infty)}(|X_k|)\big)dy \notag\\
  &= \int_{(1+\varepsilon)M_n}^{\infty} t^{-2/r}dt \int_0^{(1+\varepsilon)^{2/r}M_n^{2/r}} \tau\big( e_{[y^{1/2},\infty)}(|X_k|)\big)dy \notag\\ 
  &\quad+ \int_{(1+\varepsilon)M_n}^{\infty} t^{-2/r}dt \int_{(1+\varepsilon)^{2/r}M_n^{2/r}}^{t^{2/r}} \tau\big( e_{[y^{1/2},\infty)}(|X_k|)\big)dy\notag\\ 
  &=I_{21}+I_{22}. \label{equ:11}
   \end{align} 
  For $I_{21}$, by applying Lemma 3.3 with $g(x)=x^r$, we obtain
  \begin{align} 
  I_{21} &= \frac{r}{2-r} (1+\varepsilon)^{1-2/r} M_n^{1-2/r} \int_0^{(1+\varepsilon)^{2/r}M_n^{2/r}} \tau\big( e_{[y^{1/2},\infty)}(|X_k|)\big)dy \notag\\
   &\le \frac{r}{2-r} (1+\varepsilon)^{1-2/r} M_n^{1-2/r} \tau(|X_k|^r)\int_0^{(1+\varepsilon)^{2/r}M_n^{2/r}} y^{-r/2}dy \notag\\ &= \frac{2r}{(2-r)^2}\tau(|X_k|^r). \label{equ:12}
   \end{align} 
   For $I_{22}$,
    \begin{align}
     I_{22} &= \int_{(1+\varepsilon)^{2/r}M_n^{2/r}}^{\infty} \tau\big( e_{[y^{1/2},\infty)}(|X_k|)\big)dy \int_{y^{r/2}}^{\infty} t^{-2/r}dt \notag\\ 
     &= \frac{r}{2-r} \int_{(1+\varepsilon)^{2/r}M_n^{2/r}}^{\infty} y^{r/2-1} \tau\big( e_{[y^{1/2},\infty)}(|X_k|)\big)dy \notag\\ 
     &\le \frac{r}{2-r} \int_0^{\infty} y^{r/2-1} \tau\big( e_{[y^{1/2},\infty)}(|X_k|)\big)dy \notag\\ 
     &= \frac{2}{2-r}\tau(|X_k|^r).\label{equ:13}
      \end{align} 
  Hence by (\ref{equ:10})--(\ref{equ:13}),
      \begin{equation}\label{equ:14}
       	 I_2 \le [(1+\varepsilon/2)^{-1}-(1+\varepsilon)^{-1}]^{-2} \left[ \frac{2r}{(2-r)^2}+\frac{2}{2-r} \right]M_n = [(1+\varepsilon/2)^{-1}-(1+\varepsilon)^{-1}]^{-2} \left(\frac{2}{2-r}\right)^2M_n.
      \end{equation} 
       By (\ref{equ:7}), (\ref{equ:8}) and (\ref{equ:14}), 
     \begin{equation}\label{equ:15}
      \tau\!\left(
\left|
\sum_{k=1}^{n} X_k
\right|^r
\right)\le \left\{ 2+\varepsilon+ [(1+\varepsilon/2)^{-1}-(1+\varepsilon)^{-1}]^{-2} \left(\frac{2}{2-r}\right)^2 \right\}M_n.
       \end{equation} 
        Note that the function 
        \[ g(\varepsilon) = 2+\varepsilon+ [(1+\varepsilon/2)^{-1}-(1+\varepsilon)^{-1}]^{-2} \left(\frac{2}{2-r}\right)^2 \] is positive and continuous on $(0,\infty)$, and \[ \lim_{\varepsilon\to0^+}g(\varepsilon) = \lim_{\varepsilon\to +\infty}g(\varepsilon) = +\infty. \] Hence $g(\varepsilon)$ attains its minimum on $(0,\infty)$. Let \[ c_r=\inf_{0<\varepsilon<\infty}g(\varepsilon). \] 
        Then $c_r$ does not depend on $n$, and (\ref{equ10}) holds.
\end{proof}
\begin{remark} Function $g(\varepsilon)$ in the proof of Theorem \ref{t3.5} is different from function $f(\varepsilon)$ in the proof of \cite[Theorem 2.1]{CBS}
\end{remark} 
\begin{remark} For the case where $r=2$, the pairwise independence of the sequence $\{X_n, n\ge1\}$ with $\tau(X_n)=0$ implies that $\{X_n, n\ge1\}$ is  the sequence of 
orthogonal operators in the Hilbert space $L^2(\mathcal{A},\tau)$ and so Inequality (\ref{equ10}) is true for $c_r=1$. For the case where $0<r\leq 1$, by  (\ref{equ:5}),  the inequality (\ref{equ10}) is also true for $c_r=1$ without any condition on the sequence $\{X_n, n\ge1\}$. 
\end{remark} 
\section{Applications}
In this section, Theorem \ref{t3.5} is applied to derive results on the mean convergence and complete moment convergence for sequences of pairwise independent self-adjoint operators. 

For this purpose, we first introduce some additional definitions and lemmas.

A real-valued function $L(\cdot)$ is said to be \textit{slowly varying} (at infinity) if it is a positive and measurable function on $[0, \infty )$, and for each $\lambda>0$, $\lim_{x\to \infty} \frac{L(\lambda x)}{L(x)}=1$.
In this paper, we assume, without loss of generality, that $(i)\; L(x)$ is continuous on $[1,\infty)$ and differentiable on $[a,\infty)$ for some sufficiently large $a$,  $(ii)\; x^rL(x)$ is strictly increasing on $[1,\infty)$, and $(iii)\; x^{-r}L(x)$ is strictly decreasing on $[1,\infty)$ (see \cite {Thanh}).
\begin{lemma}\label{l4.1}
Assume $0 < p < 2$. Let $L$ be a slowly varying function and $b_n = n^{1/p}L(n)$. Suppose that $\xi$ is a random variable satisfying 
\begin{align}\label{inq2''}
n P(|\xi| > b_n) \to 0 \quad \text{as } n \to \infty.
\end{align}
Then, the following assertions hold:
\begin{align}\label{4.2}
\frac{n}{b_n^2} \int_0^{b_n} 2x P(|\xi| > x) \,dx \to 0 \quad \text{as } n \to \infty, \quad \text{if } 1 \leqslant p < 2;
\end{align}
\begin{align}\label{4.3}
\frac{n}{b^q_n} \int_{b_n}^{\infty} x^{q-1} P(|\xi| > x) \,dx \to 0 \quad \text{as } n \to \infty, \quad \text{for all } 0 < q < p.
\end{align}
\end{lemma}
(For the detailed proofs, we refer the reader to (2.6) for $1 < p < 2$ and (2.13) for $1 \leqslant q < p$ in \cite{Thanh}, as well as (3.4) for $p=1$, (3.5) for $0 < q < 1$, and (3.16) for $0 < p < 1$ in \cite{Anh}).\\
Recall that a sequence of random variables $\{\xi_n: n \geqslant 1\}$ is said to be \textit{stochastically dominated} by a random variable $\xi$ (denoted by $(\xi_n) \prec \xi$) if there exists a positive constant $C > 0$ such that
\begin{equation}\label{dom}
P(|\xi_{n}| > t) \leqslant C P(|\xi| > t)
\end{equation}
for all $n \geqslant 1$ and for every $t > 0$. Note that in \eqref{dom}, we can choose $C=1$ without loss of generality (see \cite{RT}).

As in commutative probability,  a sequence of measurable operators $\{X, X_{n}: n\geqslant 1\}$
we write $(X_n)\prec X$ and say that $\{X_n\}$ is \textit{stochastically dominated} by $X$,
if there exists a positive real number $C >0$ such that
\begin{equation}\label{dom1}
	\tau\left[e_{(t,\infty)}(|X_{n}|)\right]\leqslant C \tau\left[e_{(t,\infty)}(|X|)\right]
\end{equation}
for all $n\geqslant 1$ and for every real number $t>0$. 

In noncommutative probability, the classical Kolmogorov–Feller weak law of large numbers for sequences of independent and identically distributed (i.i.d.) self-adjoint operators was established by Łuczak in the following theorem.

\begin{theorem} (\cite[Theorem 3.2]{Luczak})\label{L} 
Let $\{X_{n}: n \geqslant 1\}$ be a sequence of independent and identically distributed self-adjoint operators. If 
\begin{align}\label{l2}
n \tau(e_{(n, \infty)}(|X_{1}|)) \to 0 \quad \text{as } n \to \infty,
\end{align}
then
\begin{align}\label{l3}
\frac{1}{n} \sum_{i=1}^n \left( X_{i} - \tau (X_{i}e_{[0,n]}(|X_{1}|)) \right) \to 0 \quad \text{in measure as } n \to \infty.
\end{align} 
\end{theorem}
In \cite[Theorem 4(iii)]{LP}, Lindsay and Pata extended this result by showing that \eqref{l3} still holds under the weaker assumption that $\{X_n,\; n\ge1\}$  is a sequence of pairwise independent self-adjoint operators satisfying
\begin{align}\label{4.8}
\sup_{i \geqslant 1} n \tau(e_{(n,\infty)}(|X_i|)) \to 0 \quad \text{as } n \to \infty.
\end{align}
By leveraging Theorem 3.5 along with Lemma \ref{l4.1}, we further extend and improve upon these results by establishing mean convergence for weighted sums  of sequence of pairwise independent self–adjoint operators under regularly varying normalization. 


\begin{theorem}
Let  $1\leq p<2,\; 0<q<p$.  Let $L$ be a slowly varying function and 
$ b_n=n^{1/p}L(n)$.
Let $\{X_{n} \;n\geq 1\}$ be a sequence of pairwise independent self–adjoint operators satisfying the condition  
\begin{align}\label{LP100}
\sup_{i\ge1}n\tau(e_{(b_n,\infty) }(|X_i|))\to 0 \;\;as\;\; n\to\infty.
\end{align}  
Let $\{a_{n,i}, n\geq 1, 1\leq i \leq n\}$ be an array of constants satisfying
\begin{align}\label{inq2'}
\sum_{i=1}^n a_{n,i}^2\le Cn.
\end{align}
 Then
\begin{align}\label{inq200}
&  	\frac{1}{b_n}
\sum_{i=1}^n
a_{n,i}(X_{i}-\tau (X_{i}e_{[0,b_n]}(|X_{i}|)))
\xrightarrow{\mathcal{L}_q}  0, \;\;as\;\;n\to\infty\;\; if \;\; p=1,
\end{align}
\begin{align}\label{inq201}
& \frac{1}{b_n}
\sum_{i=1}^n
a_{n,i}(X_{i}-\tau (X_{i}))
\xrightarrow{\mathcal{L}_q} 0, \;\;as\;\; n\to\infty\;\;  if \;\;p>1.
\end{align}
Consequently,
\begin{align}\label{inq2002}
&  	\frac{1}{b_n}
\sum_{i=1}^n
a_{n,i}(X_{i}-\tau (X_{i}e_{[0,b_n]}(|X_{i}|)))
\rightarrow 0\;\; in\;\; measure \;\;as\;\; n\to\infty, \;\; if \;\; p=1,
\end{align}
\begin{align}\label{inq2003}
&  	\frac{1}{b_n}
\sum_{i=1}^n
a_{n,i}(X_{i}-\tau(X_{i}))
\rightarrow 0\;\; in\;\; measure \;\;as\;\; n\to\infty, \;\; if \;\; p>1.
\end{align}
\end{theorem}
\begin{proof}

Set
$$
Y_{n,i}
=
X_{i} e_{[0,b_n]}(|X_{i}|),
\qquad
Z_{n,i}
=
X_{i}-Y_{n,i}.$$
Let $ \xi_{n}, (n\geqslant 1)$ be the random variables such that $|\xi_{n}|$ 
 has distribution function $F_{|\xi_{n}|}(x)=\tau\left[e_{[0,x]}(|X_n|)\right]$. Using \ref{LP100} and the monotonicity of the function $F(x)= 1-\sup_{i\ge1}\tau(e_{(x,\infty) }(|X_i|))$,  we have
 \begin{align}\label{LP}
1-\sup_{i\ge1}P(|\xi_{i}|>x)=1-\sup_{i\ge1}\tau(e_{(x,\infty) }(|X_i|))\to 1 \;\;as\;\; x\to\infty.
\end{align}
Applying \cite[Theorem 2.1]{RT}, we conclude that
$$
F(x)=1-\sup_{i\ge1}\tau\bigl(e_{(x,\infty)}(|X_i|)\bigr)
$$
is the distribution function of a random variable $\xi$ such that $\xi_{n}\prec \xi$. Moreover,
\begin{align}\label{LP1}
nP(|\xi|>b_n)
=n\sup_{i\ge1}\tau\bigl(e_{(b_n,\infty)}(|X_i|)\bigr)
\longrightarrow 0
\qquad\text{as }n\to\infty.
\end{align}
Therefore, using the orthogonality of the sequence ${Y_{ni}-\tau(Y_{ni}) : i\ge1}$, we obtain
\begin{align}\label{inq 23}
	&   \left\|  \frac{1}{b_n}\sum_{i=1}^n a_{n,i}(Y_{n,i}-\tau(Y_{n,i}))
\right\|_{2}^2\nonumber \\
	& \indent =\frac{1}{b_n^2}  \left\| \sum_{i=1}^n a_{n,i}(Y_{n,i}-\tau(Y_{n,i}))\right\|_{2}^2 \nonumber\\
	& \indent =  \frac{1}{b_n^2}\sum_{i=1}^n \left\| a_{n,i}(Y_{n,i}-\tau(Y_{n,i}))\right\|_{2}^2\nonumber \\
&\leq\frac{1}{b_n^2}\sum_{i=1}^n a_{n,i}^2\left\| Y_{n,i} \right\|_2^2=\frac{1}{b_n^2}\sum_{i=1}^n a_{n,i}^2 \, \tau\!\left(|X_{n,i}|^2 e_{[0,b_n]}(|X_i|)\right) \nonumber\\
&\le \frac{1}{b_n^2}\sum_{i=1}^n a_{n,i}^2 \int_0^{b_n} 2x \, \tau\!\left(e_{(x, \infty}(|X_i|)\right)\,dx \nonumber\\
& =\frac{1}{b_n^2}\sum_{i=1}^n a_{n,i}^2 \int_0^{b_n} 2x \,P(|\xi_i|>x) \,dx \nonumber\\
&\le \frac{C n}{b_n^2} \int_0^{b_n} 2x \, P(|\xi|>x)\,dx \to 0 \;\; as\;\; n\to\infty
\end{align}
	by (\ref{LP1}) and (\ref{4.2}). Thus,
\begin{align*}
	   \left\|  \frac{1}{b_n}\sum_{i=1}^n a_{n,i}(Y_{n,i}-\tau(Y_{n,i})),
\right\|_{2}  \to0 \;\; as\;\; n\to\infty.
	\end{align*}
This implies
\begin{align*}
	   \left\|  \frac{1}{b_n}\sum_{i=1}^n a_{n,i}(Y_{n,i}-\tau(Y_{n,i}))
\right\|_{q}  \to 0 \;\; as\;\; n\to\infty.
\end{align*}
Hence,
\begin{align}\label{inq10}
	    \frac{1}{b_n}\sum_{i=1}^n a_{n,i}(Y_{n,i}-\tau(Y_{n,i}))
\xrightarrow{\mathcal{L}_q} 0 \;\; as\;\; n\to\infty.
\end{align}
Next,  applying H\"{o}lder's inequality,
 we obtain from (\ref{inq2'})  that for all $0<q<2$,
\[
\sum_{i=1}^{n} |a_{n,i}|^q
\le
n^{\frac{2-q}{2}}
\sum_{i=1}^{n} (a_{n,i}^{\,2})^{q/2}
\le
C n.
\]

Now, for  $0<q<p=1$, using Lemma 3.4 for $q<1$, we obtain 
\begin{align*}
&\left\|  \frac{1}{ b_n}\sum_{i=1}^n a_{n,i} Z_{ni}  \right\|_{q}^q\\
&=\tau\Big(|\frac{1}{b_n}\sum_{i=1}^{n} a_{n,i}Z_{n,i})|^q\Big)
\leq \frac{1}{b^q_n}\sum_{i=1}^{n} a_{n,i}^q\tau(|Z_{n,i}|^q|)\\
&=
\frac{1}{b^q_n}\sum_{i=1}^{n} a_{n,i}^q
\tau(|X_{i}|^qe_{(b_n, \infty)}(|X_{i}|))\\
&= \frac{1}{b^q_n}\sum_{i=1}^{n} a_{n,i}^q
\big( \int_{b_n}^{\infty}qx^{q-1} \tau(e_{(x,\infty)}(|X_i|))\, dx
+ b_n^q\tau(e_{(b_n,\infty)}(|X_i|))\big)\\
&= \frac{1}{b^q_n}\sum_{i=1}^{n} a_{n,i}^q
\big( \int_{b_n}^{\infty}qx^{q-1} P(|\xi_i|>x)\, dx
+ b_n^qP(|\xi_i|>b_n)\big)\\
&\le \frac{Cn}{b^q_n}\sum_{i=1}^{n} 
\big( \int_{b_n}^{\infty} P(|\xi|>x)\, dx
+ C nb_n^qP(|\xi_i|>b_n)\big)\to 0\;\;as \;\;n\to \infty
\end{align*}
by (\ref{LP1}) and (\ref{4.3}). So,
\begin{align}\label{inq3'}
\frac{1}{b_n}\sum_{i=1}^{n} a_{n,i}Z_{n,i} \xrightarrow{\mathcal{L}_q}  0 \;\;as\;\;n\to\infty.
\end{align}
Combining (\ref{inq10}) and (\ref{inq3'}) yields (\ref{inq200}).

For case where $1<p<2$ . To prove (\ref{inq201}) we need to show that

\[\tau\Big(|\frac{1}{b_n}\sum_{i=1}^{n} a_{n,i}(Z_{n,i}-\tau(Z_{n,i})|^q\Big) \to 0\quad\text{as}\quad n\to \infty.\]

Applying Theorem 3.5   and Lemma 3.4 for the pairwise independent operators $Z_{n,i}-\tau (Z_{n,i}) (1\le i\le n)$, we obtain
\begin{align*}
	\tau\Big(|\frac{1}{b_n}\sum_{i=1}^{n} a_{n,i}(Z_{n,i}-\tau(Z_{n,i})|^q\Big)
	&\leq C\frac{1}{b^q_n}\sum_{i=1}^{n} |a_{n,i}|^q\,\tau(|Z_{n,i}-\tau(Z_{n,i})|^q)\\
	&\leq C\frac{1}{b^q_n}\sum_{i=1}^{n} |a_{n,i}|^q\,\tau(|Z_{n,i}|^q)
	\end{align*}
\begin{align}\label{inq3,'}
	&= C\frac{1}{b^q_n}\sum_{i=1}^{n} |a_{n,i}|^q
	\tau(|X_{i}|^qe_{(b_n, \infty)}(|X_{i}|))
	\to 0\quad\text{as}\quad n\to \infty
\end{align}
by (\ref{inq3'}).
Combining (\ref{inq10}) and (\ref{inq3,'}) we obtain (\ref{inq201}).
\end{proof}

If $(X_n)\prec X$ and $n\tau(e_{(b_n,\infty)}(|X|)\to 0$ as $n\to\infty$, then 
$$\sup_{i\ge1}n\tau(e_{(b_n,\infty) }(|X_i|))\leq Cn\tau(e_{(b_n,\infty)}(|X|) \to 0 \;\;as\;\; n\to\infty.$$
Therefore, $\{X_{n} \;n\geq 1\}$ satisfies \eqref{LP100}, and we have
\begin{corollary}\label{cor} Let $\{X_{n} \;n\geq 1\}$ be a sequence of pairwise independent self–adjoint operators such that $(X_n)\prec X$. Let  $1\leq p<2$. Let $L$ be a slowly varying function and $ b_n=n^{1/p}L(n)$. If 
\begin{align*}
n\tau(e_{(b_n,\infty) }(|X|))\to0\;\; as \;\;n\to \infty,
\end{align*}
then for  every array $\{a_{n,i}, n\geq 1, 1\leq i \leq n\}$  of constants satisfying (\ref{inq2'}), we obtain \eqref{inq200}
\eqref{inq201}, \eqref{inq2002} and \eqref{inq2003}.
\end{corollary}
\begin{remark} Similar results to the Corollary 4.4 were proved in \cite[Theorems 3.1 and  3.2]{Q}. However, in the case $1<p<2$,  mean convergence was established only for $q=1$. The reason is that, in noncommutative probability, the von Bahr-Esseen inequality has not yet been established for martingale difference sequences.
\end{remark} 

As in \cite{QSS2}, a sequence $\{X_{n} \;n\geq 1\} \subset L^r(\mathcal{A},\tau)$ is said to be $r-th$ uniform integrability in the Cesàro sense if 
\[
\lim_{t\to\infty} \sup_{n\ge1} \frac{1}{n}\sum_{k=1}^n 
\tau\big(|X_k|^r e_{(t,\infty)}(|X_k|)\big)=0.
\]
The following theorem shows that this condition is sufficient for the $L^r$-mean convergence of the normalized partial sums.
\begin{theorem}
Let $1<r<2$ and let $\{X_{n} \;n\geq 1\} \subset L^r(\mathcal{A},\tau)$ be a sequence of 
pairwise independent self-adjoint operators with $\tau(X_n)=0$ for $n \ge 1$. If $\{X_{n} \;n\geq 1\}$ is  $r-th$ uniform integrability in the Cesàro sense, then
\[
 n^{-1/r}\sum_{k=1}^n X_k \xrightarrow{\mathcal{L}_r}  0, \;\;as\;\;n\to\infty
\]
\end{theorem}
\begin{proof}
Applying Lemma 3.4,  Theorem 3.5,  the inequality (\ref{equ 3}) for $r<2$ and noting that $\tau(X_n)=0$ for $n \ge 1$, we obtain
\begin{align*}
\tau\left(| n^{-1/r}\sum_{k=1}^n X_k|^r \right)
&\le C\, \tau\left(| n^{-1/r}\sum_{k=1}^n 
\big(x_k e_{(t,\infty)}(|X_k|)-\tau(X_k e_{(t,\infty)}(|X_k|)\big)|^r\right) \\
&\quad + C\, \tau\left(| n^{-1/r}\sum_{k=1}^n 
\big(X_k e_{[0,t]}(|X_k|)-\tau( X_k e_{[0,t]}(|X_k|) \big)|^r\right).\\
&\le C n^{-1} \sum_{k=1}^n 
\tau(|x_k|^r e_{(t,\infty)}(|X_k|))
+ C n^{-1}\left( \sum_{k=1}^n \tau(X_k^2  e_{[0,t]}(|X_k|)) \right)^{r/2}.\\
&\le C \sup_{m\ge1}\frac{1}{m}\sum_{k=1}^m 
\tau(|X_k|^r e_{(t,\infty)}(|X_k|))
+ C n^{-1+r/2} t^r.
\end{align*}
Letting $n\to\infty$ and then $t\to\infty$ yields the result.
\end{proof}

\begin{theorem}
Let $1<r<2$ and let $\{X_{n} \;n\geq 1\}\subset L^r(\mathcal{A},\tau)$ be a sequence of 
pairwise independent self-adjoint operators with $\tau(X_n)=0$ for $n \ge 1$.  Assume
\[
\lim_{t\to\infty} t^r \sup_{n\ge1}\frac{1}{n}\sum_{k=1}^n 
\tau(e_{(t,\infty)}(|X_k|))=0.
\]
Then for any $0<p<r$,
\[
n^{-1/r}\sum_{k=1}^n X_k \xrightarrow{\mathcal{L}_p}  0, \;\;as\;\;n\to\infty.
\]
\end{theorem}
\begin{proof}
It suffices to consider $1<p<r$. As in the proof of Theorem 4.2, we have
\begin{align*}
\tau\left(| n^{-1/r}\sum x_k |^p\right)
&\le C\, \tau\left(| n^{-1/r}\sum 
(X_ke_{(n^{1/r},\infty)}(|X_k|))-\tau(X_ke_{(n^{1/r},\infty)}(|X_k|)))|^p\right) \\
&\quad + C\, \tau\left(| n^{-1/r}\sum 
(X_ke_{(0,n^{1/r}]}(|X_k|)-\tau(X_ke_{(0,n^{1/r},]}(|X_k|))|^p\right)\\
&=I_1+I_2
\end{align*}

For $I_1$, using Theorem 3.5  and the dominated convergence theorem
\begin{align*}
I_1&\le C n^{-p/r}\sum_{k=1}^n \tau(|x_k|^p e_{(n^{1/r},\infty)}(|X_k|))\\
&\le C n^{1 - p/r} \int_{n^{1/r}}^\infty t^{p-1} \sup_{m \ge 1} m^{-1} \sum_{k=1}^m \tau( e_{(t,\infty)}(|X_k|)dt \\
&\quad + C n \sup_{m \ge 1} m^{-1} \sum_{k=1}^m\tau( e_{(n^{1/r},\infty)}(|X_k|)) \to 0 \;\;as\;\;n\to\infty.
\end{align*}

For $I_2$, Applying the inequality (\ref{equ 3})  for $r<2$ and the dominated convergence theorem, we get 
\begin{align*}
I_2&\le C\left(
\tau\left| n^{-1/r}\sum (x_k X_ke_{(0,n^{1/r}]}(|X_k|))-\tau(X_ke_{(0,n^{1/r}]}(|X_k|)))\right|^2
\right)^{p/2}.\\&\le C \left( n^{-2/r} \sum_{k=1}^n E X_k^2 e_{(n^{1/r},\infty)}(|X_k|))  \right)^{p/2} \\
&\le C \left( n^{1 - 2/r} \int_0^{n^{1/r}} t \sup_{m \ge 1} m^{-1} \sum_{k=1}^m e_{(t,\infty)}(|X_k|)) \, dt \right)^{p/2} \to 0 \;\;as\;\;n\to\infty.
\end{align*}
Hence the proof is completed.
\end{proof}
\begin{remark} Theorems 4.1- 4.3 can be extended to triangular arrays and double arrays of pairwise independent self-adjoint operators by the same technique.
\end{remark} 

The following theorem shows the complete  moment convergence for sequences of pairwise independent self–adjoint operators. 
\begin{theorem}
Let $1<r<2$ and $\{X_{n} \;n\geq 1\}$ be pairwise independent and identically distributed operators with $\tau(X_n)=0$. 
Assume
\[
\tau(|X|^r \log(1+|X|))<\infty.
\]
Then
\[
\sum_{n=1}^\infty n^{-1}\,
\tau\left(\left| n^{-1/r}\sum_{k=1}^n X_k \right|^r\right)
<\infty.
\]
\end{theorem}
\begin{proof}
The assumption implies
\[
\sum_{n=1}^\infty n^{-1}\tau(|X|^r e_{(n^{1/r},\infty)}(|X|))<\infty
\]
and
\[
\sum_{n=1}^\infty n^{-2/r}\log n \, \tau(|X|^2 e_{(n^{1/r},\infty)}(|X|))<\infty.
\]

Using the same decomposition as in the proof  of Theorem 4.2,  applying   Theorem 3.5 and  the inequality (\ref{equ 3}) for $r<2$, we get
\begin{align*}
\sum_{n=1}^\infty n^{-1}\tau\left(| n^{-1/r}\sum X_k|^r \right)&\le c \sum_{n=1}^\infty n^{-1} \tau\left(| n^{-1/r} \sum_{k=1}^n \left( X_k e_{(n^{1/r},\infty)}(|X_k|) - \tau( X_k e_{(n^{1/r},\infty)}(|X_k|)) \right)|^r \right) \\
&\quad + C \sum_{n=1}^\infty n^{-1} \tau\left(| n^{-1/r} \sum_{k=1}^n \left( X_k e_{(0,n^{1/r}]} (|X_k|) - \tau( X_k e_{(0,n^{1/r}]} (|X_k|)) \right) \right|^r \\
&\le C\sum_{n=1}^\infty n^{-1}\tau(|X_k|^r e_{(n^{1/r},\infty)}(|X_k|)) \\
&\quad + C \left(\sum_{n=1}^\infty n^{-1}(\log n)^{-r/(2-r)}\right)^{(2-r)/2} \\
&\quad \times \left(\sum_{n=1}^\infty n^{-1-2/r}\log n \,
\tau\left|\sum (X_k e_{(0,n^{1/r}]} (|X_k|)-\tau(X_k e_{(0,n^{1/r}]} (|X_k|)))\right|^2\right)^{r/2}.\\
&\le C + C \left( \sum_{n=1}^\infty n^{-2/r} \log n \, \tau(|X|^2  e_{(0,n^{1/r}]} (|X|) ) \right)^{r/2}
< \infty.
\end{align*}
\end{proof}
\section*{Declarations}The authors has no competing interests to declare that are relevant to the content of this paper.
\section*{Acknowledgments}
This research is funded by the Vietnam National Foundation for Science and Technology Development (NAFOSTED) under grant number 101.03-2025.09


\begin{thebibliography}{0}
\bibitem{Anh} Anh, T. Q., Huyen, N. T. H., Thành, L. V., Trang, V. T. Q.,  \textit{On the Kolmogorov-Feller-Gut weak law of large numbers for triangular arrays of rowwise and pairwise negatively dependent random variables.} Math. Slovaca 75 (2025), no. 6, 1471--1482.
\bibitem{A} Armstrong, T. B.; Kolesár, M.,  \textit{Finite-sample optimal estimation and inference on average treatment effects under unconfoundedness}. Econometrica 89 (2021), no. 3, 1141--1177.
\bibitem{Bry}  Bryc W., W. Smolenski W., \textit{Moment conditions for almost sure convergence of weakly correlated random variables}, Proc. Amer. Math. Soc. 119 (1993) 629–635.
\bibitem{Cha}  Chatterji S.D., \textit{An Lp-convergence theorem}, Ann. Math. Statist. 40 (1969) 1068–1070.

	\bibitem{CBS} Chen, P.; Bai, P; Sung, S. H. \textit{The von Bahr–Esseen moment inequality for pairwise independent random variables and applications.} J. Math. Anal. Appl. 419 (2014), no. 2, 1290--1302.
	 \bibitem{Fack-Kosaki86}  Fack T. and  Kosaki H.,\textit{Generalized $s$-numbers of $\tau$-measurable operators}, Pacific J. Math. \textbf{123} (1986), 269--300.


	\bibitem{Ju1}  Junge M and  Xu Q., \textit{Noncommutative Burkholder/Rosenthal inequalities. II. Applications}.  Israel J. Math. 167 (2008), 227–282.
	 \bibitem{Ju2}Junge M.  and  Zeng Q., \textit{ Noncommutative Bennett and Rosenthal inequalities}.  Ann. Probab. 41 (2013), no. 6, 4287–4316.
	 \bibitem{LP}Lindsay M.J.---   Pata  V., \textit{Some weak laws of large numbers in noncommutative probability}, Math. Z. 226 (1997), 533–543.
	 \bibitem{le}Lei, L., Candès, E, J., \textit{Conformal inference of counterfactuals and individual treatment effects}. J. R. Stat. Soc. Ser. B. Stat. Methodol. 83 (2021), no. 5, 911--938.
	 \bibitem{Luczak}  \L{}uczak A., \textit{Laws of large numbers in von Neumann algebras and related results}, Studia Math. \textbf{81} (3) (1985) 231--243. 
	\bibitem{Q}Quang, N. V.,   \textit {On the Feller weak law of large numbers in noncommutative probability}Slovaca doi.org/10.1515/ms-2026-0274 (2026)
\bibitem{QSS1} Quang, N.V., Son, D.T., Son, L.H., \textit{The strong laws of large numbers for positive measurable operators and applications}, Statist. Probab. Lett. {\bf 124}(2017), 110-120.
	\bibitem{QSS2} Quang, N.V., Son, D.T., Son, L.H., \textit{Some kinds of uniform integrability and laws of large numbers in noncommutative probability},  . J. Theoret. Probab. 31 (2018), no. 2, 1212--1234. 
	
 \bibitem{Ra}Randrianantoanina N. , \textit{A weak type inequality for noncommutative martingales and applications}, Proc. Lond. Math. Soc. 91 (2005), no. 3, 509–544.
  \bibitem{Ra2}Randrianantoanina, Na., Wu, L., \textit{Noncommutative Burkholder/Rosenthal inequalities associated with convex functions.} Ann. Inst. Henri Poincaré Probab. Stat. 53 (2017), no. 4, 1575--1605
 \bibitem{RT} Rosalsky, A., Thanh, L. V., \textit{A note on the stochastic domination condition and uniform integrability with applications to the strong law of large numbers}, Statist. Probab. Lett. \textbf{178} (2021), 109181, 10 pp.
 \bibitem{st} Staudt, T, Hundrieser, S., \textit{Convergence of empirical optimal transport in unbounded settings}. Bernoulli 31 (2025), no. 3, 1929--1954.
 \bibitem{Ta}Talebi, A.; Moslehian, M. S.; Sadeghi, G.,\textit{Etemadi and Kolmogorov inequalities in noncommutative probability spaces}. Michigan Math. J. 68 (2019), no. 1, 57--69.
		\bibitem{Thanh} Thanh L.V.,  \textit{Mean convergence for the maximum of weighted sums of negatively associated random variables under Gut’s condition.} Statist. Probab. Lett. 230(2026), Paper No. 110612.
		\bibitem{Ba}  von Bahr B. and Esseen C.G., \textit{Inequalities for the $r$th absolute moment of a sum of random variables}, Ann. Math. Statist. 36 (1965), 299--303.

	
		
	
	
	
	
	
\end{thebibliography}
\end{document}